\documentclass[11pt,a4paper]{article}
\usepackage[T1]{fontenc}
\usepackage[utf8]{inputenc}
\usepackage{lmodern,amsmath,amssymb,amsthm,microtype}
\ifdefined\pdfglyphtounicode
  \InputIfFileExists{glyphtounicode-cmr.tex}{}{}
\fi
\usepackage[a4paper,hmargin=26mm,top=26mm,bottom=26mm,headheight=14pt,headsep=15pt]{geometry}
\usepackage{fancyhdr,needspace,xcolor,textcomp}
\usepackage[unicode,pdfencoding=auto,bookmarksnumbered=true]{hyperref}
\definecolor{linkink}{HTML}{254B65}
\hypersetup{colorlinks=true,linkcolor=linkink,citecolor=linkink,urlcolor=linkink,
  pdftitle={Sharp quantitative stability of Euclidean double bubbles in all dimensions},
  pdfauthor={Yi'an Zhang},
  pdfsubject={Prescribed chamber volumes, sharp exponent and high-dimensional upper bounds},
  pdflang={en}}
\newtheorem{theorem}{Theorem}[section]
\newtheorem{lemma}[theorem]{Lemma}
\newtheorem{proposition}[theorem]{Proposition}
\fancypagestyle{opening}{\fancyhf{}\fancyfoot[C]{\small\thepage}}
\date{}
\ifdefined\pdfinfoomitdate\pdfinfoomitdate=1\fi
\author{Yi\textquotesingle{}an Zhang}
\begin{document}
\thispagestyle{opening}
\begin{center}
  {\LARGE\bfseries Sharp quantitative stability of\\[2pt] Euclidean double bubbles in all dimensions\par}
  \vspace{8pt}
  {\large\makeatletter\@author\makeatother\par}
\end{center}
\begin{abstract}
For every $d\ge2$ and every prescribed pair of positive chamber volumes, we prove a quadratic stability inequality for the standard double bubble $B$ in $\mathbb R^d$. Every finite-perimeter competitor with these volumes satisfies $\delta\ge c(d,\tau)\alpha^2$, where $\delta$ is the relative perimeter deficit and $\alpha$ is the normalized symmetric-difference asymmetry modulo rigid motions. The constant $c(d,\tau)>0$ depends only on $d$ and the volume ratio $\tau$, and the exponent $2$ is optimal for each fixed $d$ and $\tau$. For $d\ge3$, the proof combines a selection principle, $C^1$ graphical convergence up to the moving junction with uniform $C^{1,\beta}$ bounds, and a constrained spectral gap. At equal volumes, two separated balls minimize the deficit among clusters with zero shared interface. Their deficit is asymptotic to $\sqrt{3/(2\pi)}\,d^{-3/2}(3/4)^{d/2}$ as $d\to\infty$ and bounds the optimal stability constant from above. In each sufficiently large dimension, we construct volume-preserving perturbations $E_s\to B$ with convex chambers. They agree with $B$ near the separating disk and satisfy $\limsup_{s\to0}\delta(E_s)/\alpha(E_s)^2\le C\sqrt d\,(3/4)^{d/2}$.
\end{abstract}
\section{Introduction and main theorem}\label{sec:intro}

The three sheets of a standard double bubble in $\mathbb R^d$ meet at $120^\circ$ along a round $(d-2)$-sphere. The two outer sheets are spherical caps. The separating sheet is a spherical cap at unequal volumes and a flat disk at equal volumes. Among all clusters enclosing two prescribed positive volumes, the standard double bubble uniquely minimizes perimeter up to rigid motions. Foisy, Alfaro, Brock, Hodges and Zimba proved the planar theorem \cite{Foisy}. In $\mathbb R^3$, Hass and Schlafly treated equal volumes \cite{Hass}, and Hutchings, Morgan, Ritor\'e and Ros treated arbitrary volumes \cite{HMRR}. Reichardt, Heilmann, Lai and Spielman proved the theorem in $\mathbb R^4$ and in certain higher-dimensional cases \cite{RHLS}. Reichardt established the general result \cite{Reichardt}. Lawlor's theorem for immiscible fluids also gives the unweighted result when all surface tensions are equal \cite{Lawlor}.

How close is a cluster of small deficit to the standard double bubble? We measure distance by the normalized sum of the chamberwise symmetric differences, minimized over common rigid motions. In the plane, Cicalese, Leonardi and Maggi proved that the deficit controls the square of this asymmetry \cite[Theorem~1.1 and Remark~1.2]{CLM-stability}. The same quadratic estimate holds in every dimension at each fixed positive volume ratio.

\Needspace{10\baselineskip}
\begin{theorem}[Global stability for prescribed volumes]\label{thm:main}
Fix $d\ge2$ and $m_1,m_2>0$, and put $\tau=m_1/m_2$. Let $E=(E_1,E_2)$ be a pair
of finite-perimeter sets in $\mathbb R^d$, disjoint up to null sets, with $|E_i|=m_i$.
Let $B=(B_1,B_2)$ be the standard double bubble with these labeled volumes.
Write $|\cdot|$ for Lebesgue measure and $P(A)$ for the distributional perimeter
of a set $A$. For $F=E,B$, set $F_0=\mathbb R^d\setminus(F_1\cup F_2)$ and
$P(F)=\tfrac12\sum_{i=0}^2P(F_i)$. Define the relative perimeter deficit $\delta$
and the normalized asymmetry $\alpha$ by
\begin{gather*}
\delta=\frac{P(E)-P(B)}{P(B)},\\[2pt]
\alpha=\frac{1}{m_1+m_2}\inf_{g\in\operatorname{Isom}(\mathbb R^d)}
\big(|E_1\triangle gB_1|+|E_2\triangle gB_2|\big).
\end{gather*}
There exists a constant $c(d,\tau)>0$ such that every such cluster $E$ satisfies
\[
  \delta\ge c(d,\tau)\alpha^2.
\]
Moreover, $\delta=0$ if and only if $E$ agrees up to null sets with a rigid image of $B$, and for each fixed $d$ and $\tau$, the exponent $2$ is sharp.
\end{theorem}

For a single chamber, Fuglede's estimate for nearly spherical domains \cite{Fuglede} is a local counterpart of the sharp quantitative isoperimetric inequality of Fusco, Maggi and Pratelli \cite{FMP}. The selection principle of Cicalese and Leonardi reduces the global problem to smooth perturbations of a ball \cite{CL-selection}. For a double bubble, the three sheets share a moving boundary. Their normal displacements must therefore be compatible along the triple junction.

In dimensions $d\ge3$, the local estimate rests on a constrained spectral gap for the second variation (Section~\ref{sec:gap}). Di Matteo identified the Jacobi fields of a standard double bubble with the normal components of infinitesimal rigid motions and proposed using this nondegeneracy in a selection argument \cite[Theorem~1.2 and introduction]{DiMatteo}. The two volume constraints introduce two pressure multipliers in the equation for a constrained zero mode. We differentiate the stationarity identity in two directions along a family of standard double bubbles and test the resulting identities against the zero mode. The two volume derivatives span $\mathbb R^2$, so both multipliers vanish. Di Matteo's theorem then identifies the constrained nullspace with the $(2d-1)$-dimensional space of effective infinitesimal rigid motions. We remove these directions by fixing the midpoint of the chamber barycenters and the direction of the vector from the first barycenter to the second.

If the stability inequality fails, the selection principle gives a sequence of almost-minimizing clusters converging to $B$ in $L^1$ (Section~\ref{sec:global}). Leonardi and Maggi proved improved convergence for general bubble clusters in dimension three \cite{LM-convergence}. For a standard double bubble in any dimension $d\ge3$, the tangent cones are hyperplanes at regular points and $Y\times\mathbb R^{d-2}$ along the triple junction. Near the junction we verify the hypotheses of the $Y$-regularity theorem of Colombo, Edelen and Spolaor \cite{CES} for the selected sequence (Section~\ref{sec:junction}). This gives $C^1$ graphical convergence of the three sheets up to their common boundary, with uniform $C^{1,\beta}$ bounds. We parametrize the sheets using a common junction displacement. In these coordinates the remainder in the quadratic perimeter expansion is of smaller order than the $H^1$ energy controlled by the spectral gap.

At equal volumes the separating sheet is a flat disk. For $d\ge3$, a volume-preserving transverse stretch gives an explicit first-order coefficient for the asymmetry after minimization over rigid motions (Proposition~\ref{prop:transverse}). Section~\ref{sec:high} gives two upper bounds on the optimal equal-volume stability constant. Two separated balls minimize the relative deficit among clusters with zero shared interface. Placing the balls sufficiently far apart gives an upper bound equal to this deficit, which is asymptotic to $\sqrt{3/(2\pi)}\,d^{-3/2}(3/4)^{d/2}$ (Proposition~\ref{prop:separated}). An exponentially small stability quotient also occurs arbitrarily close to the standard double bubble. In each sufficiently large dimension, Proposition~\ref{prop:disk} constructs volume-preserving perturbations $E_s\to B$ with convex chambers that agree with $B$ near the separating disk and satisfy $\limsup_{s\to0}\delta(E_s)/\alpha(E_s)^2\le C\sqrt d\,(3/4)^{d/2}$.

\section{Volume coordinates and the constrained spectral gap}\label{sec:gap}

\subsection*{Two independent volume variations}

\Needspace{4\baselineskip}
\begin{lemma}[Rank of the volume map]\label{lem:volume}
Let $B$ be a standard double bubble with prescribed positive chamber volumes in
$\mathbb R^d$, $d\ge2$. There is a smooth two-parameter family of stationary
double bubbles through $B$ for which the chamber-volume map has invertible
Jacobian at $B$. Smooth ambient maps on a neighborhood of the closures of its
finite chambers realize this family. The two chamber barycenters are distinct
and lie on the axis of symmetry.
\end{lemma}

\begin{proof}
To construct the two volume variations, we invert about a point of the common junction. Inversion takes
the supporting spheres and planes to hyperplanes and the punctured junction sphere to their common
affine $(d-2)$-plane. Each sheet becomes a half-hyperplane bounded by this plane, with the angles
between sheets preserved. In dimension $d=2$ the three images are rays meeting at the image of the other
junction point. Since both finite chambers are bounded, the image of infinity lies in the interior of
the exterior wedge.

We parametrize the family by the position of the inverse pole. Choose coordinates $\mathbb
R^2\times\mathbb R^{d-2}$ on the inverted configuration, with polar coordinates $(r,\phi)$ in the first
factor, so that the exterior wedge $W_0$ occupies the interval $(-\pi/3,\pi/3)$ and the labeled wedges
$W_1,W_2$ occupy $(\pi/3,\pi)$ and $(-\pi,-\pi/3)$, respectively. After translation along the edge, the
pole has the form $a=s(\cos t,\sin t,0)$ with $s>0$ and $|t|<\pi/3$. Thus, up to a fixed rigid motion,
the chambers are $B_i=I_a(W_i)$ with $I_a(x)=(x-a)/|x-a|^2$, and we may vary $s,t$ in a neighborhood of
the original pole.

We verify stationarity using cyclic unit normals $n_j$ to the hyperplanes, with
$\sum_j n_j=0$. In the coordinates $z=I_a(x)$ we can write the equation and oriented unit normal of the $j$th image hypersurface in the same form for spherical and flat sheets, namely
\[
n_j\!\cdot z+(n_j\!\cdot a)|z|^2=0,\qquad
N_j(z)=n_j+2(n_j\!\cdot a)z .
\]
From the first identity we obtain $|N_j|=1$, while differentiating the normal along the hypersurface
shows that its principal curvatures are $2n_j\!\cdot a$. The three oriented mean curvatures thus sum to
zero and are the cyclic differences of three smoothly varying pressures, with exterior pressure zero.
Since the conormals sum to zero at the junction, the first variation formula proves stationarity of
perimeter minus the pressure-weighted volumes throughout the family.

We compute the rank of the volume map directly from the inversion formula
\[
V_i(s,t)=\int_{W_i}|x-a|^{-2d}\,dx=s^{-d}V_i(1,t).
\]
Since the pole stays a positive distance from both wedges on a compact neighborhood of our parameters,
and the kernel and its parameter derivatives are integrable at infinity, we may differentiate under the
integral sign. For fixed $s$, $r>0$ and $y\in\mathbb R^{d-2}$, write
\[
K(\psi)=(r^2+s^2+|y|^2-2rs\cos\psi)^{-d}.
\]
The $t$-derivative of the angular integral over $W_1$ is $K(\pi/3-t)-K(\pi-t)>0$, since the endpoint
cosines differ by $\sqrt3\sin(2\pi/3-t)>0$. Integrating against $r\,dr\,dy$ preserves the strict
inequality, while reflection in the bisector of the exterior wedge implies $V_2(s,t)=V_1(s,-t)$ and
hence $\partial_t V_2<0$. By scaling, $\partial_s V_i=-dV_i/s<0$ for both chambers. These signs show
that the volume Jacobian has positive determinant throughout the parameter range.

The same volume derivatives determine the position of the barycenters relative to one another. Write $J(z)=z/|z|^2$ and move the pole from $a$ to $a+h$. The resulting ambient map is $J(J(z)-h)$, or explicitly
\[
\frac{z-h|z|^2}{1-2h\cdot z+|h|^2|z|^2}.
\]
For small $h$ it depends smoothly on $z$ and $h$ near the closed finite chambers, so we may cut off its
velocity field $Z_h(z)=2(h\cdot z)z-|z|^2h$ outside this neighborhood. On the finite chambers $\operatorname{div} Z_h=2d\,h\cdot z$, so the divergence theorem yields $\partial_h V_i=2d V_i\,h\cdot b_i$, where
$b_i=V_i^{-1}\int_{B_i}z\,dz$. If $b_1=b_2$, the rows of the volume Jacobian would be proportional,
contrary to its invertibility. The barycenters are therefore distinct, and both lie on the axis since
each is fixed by the axial symmetries preserving the labels.
\end{proof}

\Needspace{7\baselineskip}
\subsection*{The constrained second variation}
\begin{lemma}[Coercivity modulo rigid motions]\label{lem:gap}
Let $B$ be a standard double bubble of prescribed positive chamber volumes
in $\mathbb R^d$, $d\ge3$. Orient the three sheets $\Sigma_i$ by cyclic
normals $\nu_i$, and denote their common edge by $\Gamma$. Equip
$\mathcal H=\{(u_i)\in\bigoplus_i H^1(\Sigma_i):\sum_i\operatorname{Tr}u_i=0\}$
with the direct-sum $H^1$ norm. Denote by $D:\mathcal H\to\mathbb R^2$ the
first variation of the chamber volumes, by $Q$ the Hessian of perimeter minus
the reference pressures times the chamber volumes, and by $\mathcal R$ the
space of normal components of infinitesimal rigid motions. There is a constant
$\gamma(B)>0$ such that $Q(u,u)\ge\gamma(B)\|u\|_{\mathcal H}^2$ whenever
$Du=0$ and $u\perp_{L^2}\mathcal R$, where the inner product is the sum of
the three sheetwise $L^2$ inner products.
\end{lemma}

\begin{proof}
We first record the index form on the space of compatible normal fields. Write
$\operatorname{vol}(E)=(|E_1|,|E_2|)$ and denote by $p$ the two chamber pressures of $B$, with exterior
pressure zero. The Hessian of $\mathcal F=P-p\cdot\operatorname{vol}$ at $B$ is the Euclidean index form
\cite[Theorem~2.9, (2.5)]{Milman-Xu}
\[
Q(u,w)=\sum_i\int_{\Sigma_i}(\nabla u_i\cdot\nabla w_i-|\mathrm{II}_i|^2u_iw_i)
             -\sum_i\int_\Gamma q_i u_iw_i .
\]
Here $\mathrm{II}_i$ is the second fundamental form of $\Sigma_i$, the conormal curvature coefficient
$q_i$ is constant along the round junction, and $\eta_i$ denotes the outward conormal. For compact
sheets with unweighted area and one smooth triple junction, both this formula and the approximation of
compatible fields by normal components of smooth ambient fields apply as in \cite[Sections~2.8, 5.3 and
5.6--5.8]{Milman-Neeman}.

For nonnegativity under the volume constraints, we use the fact that each component of $D$ is the
oriented integral of the normal speed over one chamber boundary. Variations supported in the interiors
of the two outer sheets change the volumes independently, so $D$ is surjective. Given a smooth variation
preserving volume to first order, we use these two directions and the implicit function theorem to
correct both volumes by parameters of order $O(t^2)$. Global minimality makes the second variation along
the corrected curve nonnegative, and stationarity of $\mathcal F$ identifies that variation with $Q$
evaluated on the original velocity. To extend $Q\ge0$ to $\ker D$, we approximate a field in $\ker D$ by
smooth ambient normal components as in \cite[Corollary~5.16]{Milman-Neeman} and use the same two
directions to correct the linear volume errors before passing to the limit.

We next identify the nullspace. Suppose $Du=0$ and $Q(u,u)=0$. For every $w\in\ker D$, expanding $Q(u+t
w,u+t w)\ge0$ in the real parameter shows that $Q(u,w)=0$, whence $Q(u,\cdot)=\lambda\cdot D$ for some
multiplier $\lambda$. Take the two velocities $v_j$ of Lemma~\ref{lem:volume} and denote by $p'_j$ the
pressure derivative in direction $j$. Differentiating stationarity along the corresponding family, we
obtain
\[
Q(v_j,w)=p'_j\cdot Dw\qquad (w\in\mathcal H).
\]
Indeed, we may transport a smooth ambient test field along the family, since its derivative pairs with
the vanishing first variation of $\mathcal F$ at $B$, and then extend the identity to $\mathcal H$ by
continuity. Testing against the zero mode and using symmetry, we find $\lambda\cdot Dv_j=Q(v_j,u)=0$. As
the vectors $Dv_j$ span $\mathbb R^2$, it follows that $\lambda=0$. Conversely, rigid motions preserve
both pressures and volumes, so their normal velocities solve the homogeneous equation.

To apply Di Matteo's classification of smooth Jacobi fields \cite[Theorem~1.2]{DiMatteo} to a weak
solution, we decompose the solution in the common angular variable transverse to the axis. Let $\Pi_k$
be the sheetwise orthogonal projection onto spherical harmonics of degree $k$. Since the metrics are
warped products in arclength from the poles, the curvature potentials are radial and the coefficients
$q_i$ are constant on the edge, $\Pi_k$ preserves the trace relation and satisfies $Q(\Pi_k
u,w)=Q(u,\Pi_k w)=0$. It preserves the volume constraint as well, since the constant angular projection
preserves every sheet integral and harmonics of positive degree have angular mean zero.

We check regularity of each projection up to the junction. In the interior it solves
$\Delta_{\Sigma_i}(\Pi_k u)_i+|\mathrm{II}_i|^2(\Pi_k u)_i=0$ and is smooth by interior elliptic
regularity, also through the axial pole, where the angular projection is an average over the orthogonal
group with a smooth weight. At the junction the orbital radius is positive for every sheet, hemispheres
included, so the finitely many radial coefficients solve nonsingular second-order linear ordinary
differential equations with smooth coefficients up to the endpoint. We can therefore integrate by parts
against all compatible traces to obtain
\[
 \sum_i (\Pi_k u)_i=0,\qquad
 \partial_{\eta_i}(\Pi_k u)_i-q_i(\Pi_k u)_i
   \ \text{is independent of }i \quad\text{on }\Gamma .
\]
To read these conditions in the sheet order of \cite[Section~3, equations (3.3),
(3.5)--(3.7)]{DiMatteo}, write the scalar fields corresponding to $v=\Pi_k u$ as
$(w_0,w_1,w_2)=(v_0,-v_1,v_2)$ and use the inward conormals $-\eta_i$. Trace compatibility then reads
$w_1=w_0+w_2$, and equality of the three conormal expressions yields the two homogeneous Jacobi boundary
conditions. By nondegeneracy each projected triple belongs to $\mathcal R$. The partial sums of the
angular expansion converge to $u$ in $L^2$, in which the finite-dimensional space $\mathcal R$ is
closed. The homogeneous kernel thus has dimension $2d-1$ and equals $\mathcal R$, and the multiplier
identity identifies the constrained nullspace $\{u:Du=0,\ Q(u,u)=0\}$ with $\mathcal R$.

To conclude the coercivity estimate, we use the compact trace inequality $\|\operatorname{Tr}u\|_2^2\le
a\|\nabla u\|_2^2+C_a\|u\|_2^2$ on the smooth sheets. Choosing $a>0$ sufficiently small, we obtain
$Q(u,u)\ge \tfrac12\sum_i\|\nabla u_i\|_2^2-C\sum_i\|u_i\|_2^2$. If the spectral gap failed, we could
find a sequence in $\ker D\cap\mathcal R^\perp$ with unit $H^1$ norm and $Q$ tending to zero. Passing to
a subsequence, we have weak convergence in $H^1$ on each sheet and strong convergence in $L^2$ on the
sheets and the junction. By lower semicontinuity and nonnegativity the limit belongs to the constrained
nullspace, and by orthogonality to $\mathcal R$ it vanishes. The trace estimate now forces the gradient
norms to tend to zero as well, contrary to the normalization.
\end{proof}

\section{The triple junction and the perimeter expansion}\label{sec:junction}

\Needspace{4\baselineskip}
\begin{lemma}[Graphical convergence to a standard double bubble]\label{lem:charts}
Let $d\ge3$. Suppose that the double bubbles $\mathcal E_j$ are perimeter almost-minimizers
with common parameters $(\Lambda,r_0)$. For every competitor that agrees with $\mathcal E_j$ outside a compact subset of a ball of
radius less than $r_0$, the perimeter of $\mathcal E_j$ is at most the competitor's perimeter
plus $\Lambda$ times the sum of the chamberwise symmetric differences. Assume that the finite-volume
chambers lie in a fixed ball, that the chambers converge in $L^1$ to a standard double
bubble $B$, and that $P(\mathcal E_j)\to P(B)$. Represent each boundary by the support of
its perimeter measure. For all sufficiently large $j$ the three labeled sheets, together
with their junction, converge to the corresponding reference sheets in local $C^1$ graphs,
with a uniform $C^{1,\beta}$ bound for some $\beta>0$. If $\Gamma$ and $\Gamma_j$ denote the
reference and approximating junctions, nearest-point projection $\Gamma_j\to\Gamma$ has an
inverse $x\mapsto x+z_j(x)$ that converges to the identity in $C^1$ and satisfies $z_j\perp
T\Gamma$. Each approximating sheet is a single normal graph over a domain in the complete
sphere or plane containing its reference sheet. The projected junction bounds this domain on
the same side as the reference sheet.
\end{lemma}

\begin{proof}
We first pass from chamberwise convergence to convergence of the interfaces as varifolds. By lower
semicontinuity the perimeter of each chamber converges, since their sum converges. For the exterior
chamber we take the $BV$ derivative of the indicator of its complement. Let $V_j$ be half the sum of the
three boundary varifolds, counting each interface once. Applying Reshetnyak's continuity theorem for
strict $BV$ convergence \cite[Theorem~1.3]{Spector} to continuous even functions of the normal, we
obtain weak convergence of $V_j$ to $V_B$. By the structure theorem for finite-perimeter partitions
\cite[Part~IV]{Maggi}, almost every point of a reduced interface belongs to the reduced boundaries of
exactly two chambers. In particular, $V_j$ is integral and the limit has multiplicity one on the sheets.

To bound the generalized mean curvature, we use the forward and backward flows of a compactly supported
ambient field $X$ as competitors for $\mathcal E_j$. For each chamber $E$, the volume swept out by its
boundary bounds its change in $L^1$ at a rate of at most $\int_{\partial^*E}|X\cdot\nu|$. Dividing the
two perimeter comparisons by time and passing to the limit, we obtain $|\delta V_j(X)|\le
C\Lambda\int|X|\,d\|V_j\|$ on each sufficiently small ball. Thus the first variation is absolutely
continuous with respect to $\|V_j\|$, with uniformly bounded generalized mean curvature. For convergence of the supports we use the uniform density bound $\|V_j\|(B(x,r))\ge c r^{d-1}$ at support points of
almost-minimizing clusters \cite[Corollary~4.6 and (4.41)]{CLM-convergence}. A support point at a fixed
positive distance from the limiting support would carry a fixed positive mass in a ball disjoint from
it, whereas every neighborhood of a point on the limiting support has positive limiting mass. Weak
convergence and the common bound on the supports now imply global Hausdorff convergence.

We construct the junction charts at the scale of the tangent cone. Let $Y$ denote three coplanar rays meeting at $120^\circ$,
and fix a reference junction point $x$, whose unique tangent cone is $C=Y\times\mathbb R^{d-2}$. Choose
a small radius $r$ at which the boundary of the ball has zero limiting mass and support points $x_j\to
x$. The mass ratio of $(V_j-x_j)/r$ in the unit ball converges to the reference mass ratio at that
scale, and the latter tends to the cone density as $r\downarrow0$. In the same order of limits the
scale-invariant squared-distance excess becomes arbitrarily small, while the mean-curvature term is
$O(r\Lambda)$. We may thus arrange both the mass bound $r^{1-d}\|V_j\|(B(x_j,r))<\tfrac32\|C\|(B(0,1))$,
first taking $r$ small and then $j$ large, and the excess bound of Colombo, Edelen and Spolaor
\cite[Definition~2.3 and Theorems~4.5--4.6]{CES}. For this cone the no-hole condition follows from the
proof of their $Y$-junction theorem. Applying that theorem in a smaller ball, we represent the support
by three $C^{1,\beta}$ graphs over half-domains with a common boundary.

Away from the junction we complete the cover using the multiplicity-one plane case of Allard's regularity theorem \cite{Allard}, as in Theorem~4.5 of Colombo, Edelen and Spolaor. By compactness we can choose finitely
many charts with uniform graph radii and H\"older bounds. After straightening the boundary and shrinking
the charts, every subsequence has a further subsequence converging in $C^1$. The limiting support
identifies the three sheets and their junction uniquely.

We recover the labels on each chart by taking a small closed ball inside each sector. Eventually these
balls meet no interface, so the $L^1$ limit determines their labels, which extend throughout the sectors
by connectedness. The pair of adjacent labels then identifies the same interface on overlapping charts.
Taking closures recovers the labeled sheets, and convergence of the supports excludes other components
outside the charts. On the common edge, nearest-point projection onto $\Gamma$ is a local
diffeomorphism. Two preimages of the same point along a subsequence would approach the same reference
point and eventually belong to a single smaller chart on which projection is injective. The image is
nonempty, open and closed in the connected manifold $\Gamma\simeq S^{d-2}$, so projection is a global
diffeomorphism. Its inverse converges in $C^1$ by the local graph representation, with displacement
normal to $\Gamma$ by the choice of projection.

For a global graph representation of sheet $i$, let $p_i$ denote nearest-point projection onto the complete
supporting sphere or plane $S_i$ in a fixed tubular neighborhood. The whole labeled sheet eventually
lies in this neighborhood, and $p_i$ is locally injective up to its boundary. Indeed, after
straightening the boundary and restricting to a convex ball or half-ball, the derivative of the chart
composed with $p_i$ stays close to an invertible linear map. On a smaller chart we thus have a uniform
lower Lipschitz bound. If two points had the same image, $\operatorname{dist}(\cdot,S_i)\to0$ would
force them toward the same reference point, contrary to this bound.

It remains to identify the graph domain. The projected sheet is a compact embedded manifold with
boundary $p_i(\Gamma_j)$, a small $C^1$ normal graph over $\partial\Sigma_i$. Translating in the normal
coordinate with a cutoff in a collar defines an ambient isotopy of the two boundaries, so the complement
of the projected boundary still has two components, corresponding to the interior and exterior of the
reference cap or disk. Within each component the interior of the projected sheet is both open and
closed. A chart at a fixed interior point selects the interior component, while a fixed exterior point
at positive distance from the reference sheet excludes the exterior one by Hausdorff convergence. The
projected sheet thus covers precisely the closure of the interior component.
\end{proof}

\Needspace{4\baselineskip}
\begin{lemma}[A common parametrization and the perimeter expansion]\label{lem:local}
Let $B$ be a standard double bubble and let $E$ have the same chamber volumes. Suppose the labeled interfaces have the three-graph structure of Lemma~\ref{lem:charts}
and are $C^1$-close to those of $B$ in those charts. Give the reference sheets cyclic normals
$\nu_i$, and let $D$ and $Q$ be the volume differential and the Hessian of perimeter minus the reference
pressures times the chamber volumes, as in Lemma~\ref{lem:gap}. The approximating sheets admit parametrizations
$F_i=x+A_i$ that coincide on the common edge. Set $U_i=A_i\cdot\nu_i$ and
$\|U\|^2=\sum_i\|U_i\|_{H^1(\Sigma_i)}^2$. The displacements satisfy $\sum_i\|A_i\|_{H^1}\le
C_B\|U\|$ and $\varepsilon=\max_i\|A_i\|_{C^1}\to0$ as the sheets converge. In these coordinates,
\[
\sum_{h=1}^2 |E_h\triangle B_h|\le C_B\|U\|,\qquad
 P(E)-P(B)=\tfrac12 Q(U,U)+O_B(\varepsilon\|U\|^2).
\]
For $h=1,2$ and every $C^1$ weight $\psi$ on a fixed ball containing
the chambers and the straight-line homotopies between the two boundaries, the chamber integrals satisfy
\begin{equation}\label{eq:transport}
 \int_{E_h}\psi-\int_{B_h}\psi
  =\sum_{i:\,\Sigma_i\subset\partial B_h}\epsilon_{hi}\int_{\Sigma_i}\psi U_i
    +O_B(\|\psi\|_{C^1}\|U\|^2).
\end{equation}
The surface integrals are taken with respect to $(d-1)$-dimensional area, with
$\epsilon_{hi}=1$ if $\nu_i$ points out of $B_h$ and $-1$ otherwise.

\end{lemma}

\begin{proof}
We first extend the junction displacement to the three sheets. By Lemma~\ref{lem:charts} the common
boundary is parametrized over $\Gamma$ by $x+z(x)$, with $z\perp T\Gamma$. Denote by $\varphi_i$ the
normal height of the target sheet over its domain in $S_i$, so that both $z$ and the heights tend to
zero in $C^1$. The tangential boundary data on $S_i$ are $a_i(x)=\log_x^{S_i}p_i(x+z(x))$. In finitely
many local trivializations we can write $a_i=G_i(x,z)$, where $G_i$ is smooth and $G_i(x,0)=0$. Hence
\[
|a_i(x)-a_i(y)|\le C\big(|z(x)-z(y)|+|x-y|\,|z(y)|\big).
\]
By the difference-quotient characterization of $H^{1/2}$ in local charts \cite[Sections~2--3]{Fractional}, we obtain $\|a_i\|_{H^{1/2}(\Gamma)}\le
C\|z\|_{H^{1/2}(\Gamma)}$, while smooth dependence also implies $\|a_i\|_{C^1}\to0$.

For the extension into a smooth collar of $\Sigma_i$ we choose a tangential field $W_i$ satisfying
\[
\|W_i\|_{H^1}\le C\|a_i\|_{H^{1/2}},\qquad
\|W_i\|_{C^1}\le C\|a_i\|_{C^1}.
\]
To construct $W_i$, take a partition of unity and smooth local tangent frames, and extend each component
by $\chi(t)\int\eta(y)a_i(x-ty)\,dy$, where $\eta$ is a smooth compactly supported kernel of integral
one and $\chi=1$ near $t=0$. Differentiation proves the $C^1$ estimate. For the $H^1$ estimate, observe
that at frequency $\xi$ the tangential and normal derivative multipliers are $i\xi\,\widehat\eta(t\xi)$
and $\xi\cdot\nabla\widehat\eta(t\xi)$, respectively. Their squared moduli each integrate over $t>0$ to
at most $C|\xi|$, so the estimate follows by Plancherel's theorem, with bounded lower-order terms from
the cutoff and changes of coordinates.

We now fit the three sheets to the same boundary parametrization. Define $y_i(x)=\exp_x^{S_i}W_i(x)$,
which is close to the identity in $C^1$. Local invertibility on finitely many small convex charts and
compactness ensure global injectivity. The image has the boundary $p_i(x+z)$ of the target graph domain
and lies on the same side, so it covers that domain. Thus the maps $F_i=y_i+\varphi_i(y_i)\nu_i(y_i)$
all equal $x+z$ on the common edge. The traces of $U$ are compatible, and resolving the edge
displacement along the three equiangular normals yields the pointwise identity
\[
z=\tfrac23\sum_i(\operatorname{Tr}U_i)\nu_i .
\]
In particular, the trace theorem implies $\|z\|_{H^{1/2}}\le C\|U\|$. To recover the full displacements,
write $\beta_i=(y_i-x)\cdot\nu_i(x)$ and $\zeta_i=\nu_i(y_i)\cdot\nu_i(x)$. Then
$\varphi_i(y_i)=(U_i-\beta_i)/\zeta_i$ on the entire sheet, where $\zeta_i\ge1/2$ and the reciprocal is
uniformly bounded in $C^1$. Since the exponential map restricts to the identity on the zero section, the
chain rule implies $\|y_i-x\|_{H^1}+\|\beta_i\|_{H^1}\le C\|W_i\|_{H^1}$. Substituting in $F_i$, we
obtain $\sum_i\|A_i\|_{H^1}\le C\|U\|$, while $C^1$ convergence of the graphs implies
$\max_i\|A_i\|_{C^1}\to0$.

We next express the chamber differences in terms of the swept interfaces. Orient the boundary of each
finite-volume chamber by its outward normal and denote by $T_h$ the corresponding signed sum of the
pushforwards of $[0,1]\times\Sigma_i$ under the straight-line homotopies $H_i(t,x)=x+tA_i(x)$. On the
junction the homotopies agree and their lateral boundary currents have opposite orientations, so
$\partial T_h=\partial([\![E_h]\!]-[\![B_h]\!])$ in $\mathbb R^d$. The difference between the swept
current and the chamber difference is compactly supported and closed, hence vanishes by the constancy
theorem \cite{Federer}. We conclude that
\[
|E_h\triangle B_h|=\mathbf M(T_h)
 \le \sum_{i:\,\Sigma_i\subset\partial B_h}\int_{[0,1]\times\Sigma_i}|\operatorname{Jac}_dH_i|
 \le C\sum_i\int_{\Sigma_i}|A_i| .
\]
To compute the weighted chamber difference, we test $T_h$ against $\psi$ times the Euclidean volume
form. For an orthonormal tangent frame $(\tau_a)$ the determinant has columns
$A_i,\tau_a+t\nabla_{\tau_a}A_i$. Its linear term is $\epsilon_{hi}U_i$ and the remaining terms are
bounded by $C|A_i||\nabla A_i|$ for small $\varepsilon$. Replacing $\psi(x+tA_i)$ by $\psi(x)$ costs at
most $C\|\nabla\psi\|_\infty |A_i|^2$ in the integrand, so Cauchy--Schwarz and the displacement estimate
prove \eqref{eq:transport}. The choices $\psi=1$ and $\psi=x_k$ yield the volume and first-moment
expansions.

For the perimeter expansion, we apply Taylor's formula to the area density, the square root of a Gram
determinant, and to the swept-volume density. Both are smooth in $A_i,\nabla A_i$ near zero, with
integrated remainder bounded by $C\varepsilon\sum_i\|A_i\|_{H^1}^2$. When the three displacements are
restrictions of a single smooth ambient field $X$, the linear term in the Lagrangian vanishes by
stationarity and the quadratic term is $Q(U,U)/2$. Indeed, the flow and the straight-line deformation
share the same velocity, and their accelerations enter the second derivative only through the first
variation at the stationary cluster.

To extend this identity to sheetwise displacements, recall that the index form of Lemma~\ref{lem:gap} is
continuous on $\mathcal H$. Its curvature potentials are bounded, its boundary terms are bounded by
$C_B\|\operatorname{Tr}u_i\|_2\|\operatorname{Tr}w_i\|_2$, and projection onto the fixed smooth normal
is continuous on $H^1$. We approximate the three $C^1$ displacements $A_i$ by ambient fields as follows.
Extend their common boundary value $z$ to a $C^1$ ambient field by nearest-point projection onto
$\Gamma$ in a tubular neighborhood. Replace $A_i$ by this extension in a collar of width $\rho$ and
interpolate over the next collar of width $\rho$. Since the fields differ there by $O(\rho)$, the
interpolated gradients remain bounded as the collar shrinks, and the modified fields converge to $A_i$
in sheetwise $H^1$. For fixed $\rho$ the remaining supports are compact and disjoint, so we can extend
sheet by sheet, join the extensions to the common field and approximate by smooth ambient fields. The
linear and quadratic Taylor coefficients are integrals of linear and quadratic expressions in
$A_i,\nabla A_i$, continuous in sheetwise $H^1$. Passing to the limit, we find that the linear
coefficient vanishes for $A_i$ and the quadratic coefficient is $Q(U,U)/2$. As both chamber volumes are
fixed, the change in the Lagrangian equals the perimeter difference, with the stated remainder by the
$H^1$ displacement bound.
\end{proof}

\begin{lemma}[First variation of the distance to the rigid-motion orbit]\label{lem:orbit}
Let $B$ be a standard double bubble in dimension $d\ge3$, with
$m_i=|B_i|>0$ and $M=m_1+m_2$. Suppose $E_t$ has the same labeled volumes,
$E_0=B$, and its three labeled sheets are parametrized by embeddings
$F_{i,t}(x)=x+tX_i(x)+o(|t|)$ in $C^1(\Sigma_i)$, agreeing on the junction.
Write $\mu_i=1$ on an outer sheet and $\mu_i=2$ on the common sheet. Then
\begin{equation}\label{eq:orbit}
 \lim_{t\to0}\frac{\alpha(E_t)}{|t|}
 =\inf_{\substack{v\in\mathbb R^d\\ K^T=-K}}
 \frac1M\sum_i\mu_i\int_{\Sigma_i}|(X_i(x)-v-Kx)\cdot\nu_i|\,dS .
\end{equation}
\end{lemma}

\begin{proof}
We first compute the cost of comparing two prescribed deformations, writing $F_X(v,K)$ for the
normalized integral on the right-hand side. Consider two families of sheet parametrizations converging
to the identity in $C^1$, with displacements of order $|t|$ that converge uniformly after division by
$t$. On each subsheet at distance at least $\rho>0$ from $\Gamma$, normal projection represents both
deformations as graphs. Their heights differ by $t$ times the difference of the normal velocities, up to
a uniform error $o_\rho(|t|)$, since the projected base point moves by $O(|t|)$ and the gradient of
signed distance on the sheet is $\nu_i$. Integrating the absolute thickness with the tubular Jacobian,
which tends to one, accounts for the symmetric difference on these subsheets. The shared sheet has
weight two because its layer contributes to each finite chamber.

To recover the full normal-speed integral, we estimate the region omitted near the junction. In finitely
many smooth edge charts this region lies in a tube of thickness $O(|t|)$ over collars of area
$O(\rho+|t|)$, together with an $O(|t|)$-neighborhood of the codimension-two edge of volume $O(t^2)$.
After division by $|t|$, we can therefore take first $t\to0$ and then $\rho\downarrow0$. In particular
the identity matching has cost $O(|t|)$.

We next control the rigid motions over which the infimum is taken. Choose $x\mapsto p_t+R_t x$ with
matching cost within $t^2$ of the infimum. For small $t$ corresponding chambers overlap, so the
translations are bounded and all chambers under comparison lie in a fixed ball. For sets of volume $m_h$
in that ball the distance between their barycenters is at most $C|A\triangle A'|/m_h$. Comparing each
reference chamber and its rigid image through $E_t$, we deduce that their barycenters lie within
$O(|t|)$ of one another. By Lemma~\ref{lem:volume} the reference barycenters differ by $\ell e$, with
$\ell>0$ and $e$ a unit axial vector. Choosing their midpoint as origin and taking midpoints and
differences in the preceding estimate, we find $p_t=O(|t|)$ and $R_te-e=O(|t|)$. We may replace $R_t$ by
the short rotation taking $e$ to $R_te$ and fixing the orthogonal complement of their span, or by the
identity when the directions coincide. This amounts to right composition with a symmetry of both labeled
chambers, so we retain the same matching and have $R_t-I=O(|t|)$.

To identify the limit, take a sequence realizing the lower limit and pass to a subsequence on which
$p_t/t\to v$ and $(R_t-I)/t\to K$. By orthogonality $K^T=-K$, and the layer computation bounds the lower
limit from below by $F_X(v,K)$. For the reverse inequality we use the rigid motions $x\mapsto
tv+\exp(tK)x$, for which the same computation bounds the upper limit by $F_X(v,K)$ for every $v,K$.
Taking the infimum proves \eqref{eq:orbit}.
\end{proof}

For later use, consider a deformation at equal chamber volumes that commutes with every coordinate sign
change. Center the separating disk of $B$ at the origin and take its normal as the last coordinate axis,
so the last sign change interchanges the chambers. For each sign matrix $S_0$ the weighted integral is
invariant, hence $F_X(S_0 v,S_0 K S_0^T)=F_X(v,K)$. Averaging over the sign matrices cancels the
translation vectors and the off-diagonal entries of the conjugated matrices. The diagonal entries vanish
by skew-symmetry, so convexity of $F_X$ implies $\inf F_X=F_X(0,0)$.

\section{Global stability and sharpness}\label{sec:global}

\begin{proof}[Proof of Theorem~\ref{thm:main}]
We normalize the total volume using the invariance of $\delta$ and $\alpha$ under common dilations. With
$m_1+m_2=1$, the volume ratio determines both chamber volumes, and the double-bubble theorem
\cite{Reichardt} characterizes equality up to rigid motions. The planar inequality and the sharpness of
its exponent follow from Cicalese, Leonardi and Maggi \cite[Theorem~1.1 and Remark~1.2]{CLM-stability},
so we assume $d\ge3$.

\emph{Selection of almost-minimizers.} If the inequality fails, we can choose clusters with $\alpha>0$
and $\delta/\alpha^2\to0$. Since $\alpha\le2$, their perimeters tend to $P(B)$. We apply the compactness
and selection results of Cicalese, Leonardi and Maggi for clusters that uniquely minimize perimeter up
to isometries in any dimension \cite[Appendix~A, Theorem~A.1 and proof of Theorem~A.2]{CLM-stability}.
Their distance $d_c$ is half the sum of the symmetric differences over all three chambers. Writing $S$
for the sum over the two finite chambers, we have $S/2\le d_c\le S$, also after minimization over rigid
motions, and their unnormalized perimeter deficit is $P(B)\delta$. By their Theorem~A.1 the asymmetry
tends to zero, so we can align the chambers to converge in $L^1$ to those of $B$. It follows that the
local limiting quotient $\kappa$ in their (A.2) vanishes. From (A.31)--(A.34) in the proof of their
Theorem~A.2 we thus obtain a sequence $E_j$ of the prescribed volumes, with both finite chambers in a
fixed ball, $E_j\to B$ chamberwise in $L^1$, $P(E_j)\to P(B)$, and
\[
\alpha(E_j)>0,\qquad \delta(E_j)/\alpha(E_j)^2\to0.
\]

To derive a uniform perimeter comparison, write $a(F)=\inf_g d_c(F,gB)$ and let $a_j$ denote the
asymmetry of the initial recovery sequence. By (A.30) and (A.54), $E_j$ minimizes
$P(F)+|a(F)-a_j|^{3/2}$ at the prescribed volumes. The asymmetries at these volumes lie in a bounded
interval on which the penalties have a common Lipschitz constant $L$. Since $|a(F)-a(G)|\le d_c(F,G)$,
comparison with any cluster $G$ of the same volumes yields $P(E_j)\le P(G)+L d_c(E_j,G)$.

To allow local competitors of different volumes, let $\rho,\epsilon_0,R_0,C_0>0$ be the
volume-correction constants for $B$. For large $j$, convergence of the chambers and their perimeters
ensures $d_c(E_j,B)\le\epsilon_0$ and $P(E_j)\le2P(B)$. Choose $r_0\le\rho$ so that $\omega_d
r_0^d<\tfrac12\min(m_1,m_2)$, where $\omega_d$ is the volume of the unit ball. Given $x\in\mathbb R^d$
and $0<r<r_0$, consider a cluster $F$ differing from $E_j$ only on a set compactly contained in
$B(x,r)$. By the choice of radius both finite chambers of $F$ have positive volume, and conditions (A.4)
and (A.5) of the volume-fixing theorem hold. Correcting $F$ in $B(0,R_0)\setminus\overline{B(x,\rho)}$
produces a competitor $F'$ of volume vector $\mathbf m=(m_1,m_2)$. By \cite[Theorem~A.4 and
(A.7)--(A.10)]{CLM-stability} the correction satisfies
\[
\begin{aligned}
&\max\left\{|P(F')-P(F)|,\ |d_c(F',E_j)-d_c(F,E_j)|\right\}\\
&\hspace{3em}\le C_0 P(E_j)|\operatorname{vol}(F)-\mathbf m|\le C_B d_c(F,E_j).
\end{aligned}
\]
For the last inequality we bounded each volume error by the symmetric difference with the corresponding
chamber of $E_j$. Taking $G=F'$ in the fixed-volume comparison, we obtain $P(E_j)\le P(F)+\Lambda
d_c(F,E_j)$ with $\Lambda=C_B+L(1+C_B)$ independent of $j,x,r,F$. Since the perimeters of $E_j$ and $F$
agree off $B(x,r)$, we may cancel their common part to obtain the local comparison of
Lemma~\ref{lem:charts} with the same $\Lambda$ and $r_0$.

\emph{Fixing the rigid motions.} By Lemma~\ref{lem:charts} we have local $C^1$ graphs for the sheets and
their common edge. To align them, recall from Lemma~\ref{lem:volume} that the reference barycenters
$b_i=m_i^{-1}\int_{B_i}x$ are distinct, and choose the origin and axial unit vector $e$ so that
$(b_1+b_2)/2=0$ and $b_1-b_2=\ell e$ with $\ell>0$. The barycenters of $E_j$ converge to $b_i$ by $L^1$
convergence and the uniform support bound. We translate their midpoint to zero and rotate their
difference into the direction $e$ in the plane of the two directions. These rigid motions tend to the
identity and preserve the volumes, deficit and almost-minimality, as well as the convergence of the
graphs. For the aligned clusters let $A_i$ and $U_i$ be the displacements and normal components of
Lemma~\ref{lem:local}. At fixed volumes, the linearizations of the chamber barycenters, their midpoint
and their transverse difference are
\[
 \begin{aligned}
 M_h(w)&=m_h^{-1}\sum_{i:\,\Sigma_i\subset\partial B_h}
                    \epsilon_{hi}\int_{\Sigma_i}x w_i\,dS,\\
 Lw&=\left(\frac{M_1(w)+M_2(w)}2,\
            \operatorname{proj}_{e^\perp}(M_1(w)-M_2(w))\right).
 \end{aligned}
\]
Both components of $L$ are bounded on $\mathcal H$. Applying \eqref{eq:transport} with weights $1$ and $x_k$ to the exact volume and barycenter conditions, we obtain
\[
 |DU|+|LU|\le C\|U\|_{\mathcal H}^2 .
\]

We claim that these moment conditions detect every effective infinitesimal rigid motion. If $k$ is the
normal component of $x\mapsto v+Kx$, with $K$ skew-symmetric, differentiation of the barycenters yields
$Lk=(v,\ell Ke)$. For every $v$ and $q\perp e$ we can choose $K$ with $\ell Ke=q$, whereas $Lk=0$
implies $v=0$ and $Ke=0$. The remaining rotations fix the axis pointwise and hence preserve each cap or
disk, so $k=0$. We have therefore shown that $L|_{\mathcal R}$ maps $\mathcal R$ isomorphically onto
$\mathbb R^d\times e^\perp$.

To apply the spectral gap, we first correct the linear volume error. Two fixed variations supported
inside the outer sheets furnish a bounded right inverse $V$ for $D$. Writing $s=\|U\|_{\mathcal H}$, we
have $s\to0$ by $C^1$ convergence on the compact reference sheets. The corrected field $u=U-VDU$
satisfies $Du=0$ and $\|U-u\|_{\mathcal H}=O(s^2)$. Decompose $u=w+k$ by $L^2$ projection onto $\mathcal
R$, with $k\in\mathcal R$ and $w\perp\mathcal R$. Since rigid fields preserve the volumes and belong to
the homogeneous kernel of $Q$ by the proof of Lemma~\ref{lem:gap}, we have $Dw=0$ and $Q(u,u)=Q(w,w)$.
The moment estimate implies $Lu=O(s^2)$, so inverting $L|_{\mathcal R}$ bounds $\|k\|_{\mathcal H}$ by
$C(\|w\|_{\mathcal H}+s^2)$. Consequently $s\le C\|w\|_{\mathcal H}+Cs^2$, and for small $s$ we may use
coercivity on $w$ and continuity of $Q$ to conclude that
\[
 Q(U,U)=Q(w,w)+O(s^3)\ge c s^2-C s^3 .
\]

To finish the global estimate, apply Lemma~\ref{lem:local} to expand the perimeter difference of $E_j$
in terms of $U$. Absorbing the remainder $o(1)\|U\|^2_{\mathcal H}$, we obtain $P(E_j)-P(B)\ge
c'\|U\|_{\mathcal H}^2$, whereas the symmetric-difference estimate with the identity matching yields
$\alpha(E_j)\le C\|U\|_{\mathcal H}$. Together these bounds contradict the vanishing quotient. At total
volume one the dimension and volume ratio determine the reference cluster up to rigid motions, so the
constant depends only on these two parameters.

\emph{Sharpness of the exponent.} To test a smaller exponent, let $T_t$ stretch by $e^t$ along the axis
$e$ and by $e^{-t}$ along a perpendicular unit vector $f$, acting as the identity on their orthogonal
complement. This volume-preserving map takes the barycenters to $T_t b_i$ and changes their distance
from $\ell$ to $e^t\ell$. Since the volume swept by the interfaces bounds the cost of the identity
matching by $O(|t|)$, we can choose rigid motions $g_t$ with cost within $O(t^2)$ of the infimum and
with corresponding chambers overlapping in positive measure for small $t$. Compactness of the closed
finite reference chambers then ensures that their images under $g_t$ and $T_t$ lie in a fixed ball. For
chambers $F_i,G_i$ of equal volume $m_i$ in this ball the barycenters satisfy $|b_i(F)-b_i(G)|\le
C|F_i\triangle G_i|/m_i$. As the barycenters of $g_tB$ remain a distance $\ell$ apart, we obtain
$\ell|e^t-1|\le C\sum_i |T_t B_i\triangle g_tB_i|$ and hence $\alpha(T_tB)\ge c|t|$. Finally, the
surface Jacobian $|T_t^{-T}\nu|$ is smooth in $t$ and $P(T_tB)$ attains its minimum at $t=0$. It follows
that $\delta(T_tB)=O(t^2)$ and $\delta(T_tB)/\alpha(T_tB)^p\to0$ for every $p<2$ at each prescribed
positive volume ratio.
\end{proof}

\subsection*{A transverse stretch at equal volumes}

\Needspace{4\baselineskip}
\begin{proposition}[First-order asymmetry of a transverse stretch]\label{prop:transverse}
Let $d\ge3$ and let both chambers of the standard double bubble $B$ have volume $m$.
Use the normalization of Theorem~\ref{thm:main}. Place the origin at the center of the
separating disk and let $e_d$ be the axial unit vector. Choose orthonormal directions $e_1,e_2$ perpendicular
to the axis. Let $T_t$ act by the factors $e^t,e^{-t}$ in these directions, respectively,
and as the identity on their orthogonal complement. Both chamber volumes are preserved
exactly, and
\[
\alpha(T_tB)=\frac4\pi |t|+o(|t|),\qquad
 \delta(T_tB)=c_{0,d}t^2+o(t^2),\qquad c_{0,d}>0 .
\]
\end{proposition}

\begin{proof}
To compute the perimeter variation, we use a common dilation, which preserves $\delta$ and $\alpha$ and
commutes with $T_t$, to normalize the outer spheres to radius one with centers $\pm e_d/2$. Since $\det
T_t=1$, the surface Jacobian at a point with unit normal $\nu$ is $|T_t^{-T}\nu|$. At $t=0$ its second
derivative is $2(\nu_1^2+\nu_2^2)-(\nu_2^2-\nu_1^2)^2$, which is nonnegative everywhere and positive on
an open subset of the outer caps. Interchanging $e_1,e_2$ preserves $B$ and conjugates $T_t$ to
$T_{-t}$, so $P(T_tB)$ is smooth and even, with $P'(0)=0$ and quadratic coefficient
$c_{0,d}=P''(0)/(2P(B))>0$.

For the asymmetry, write $H=T'_0$, so that the sheet velocity is $Hx$. As the deformation commutes with
all coordinate sign changes, we may apply the symmetry argument following Lemma~\ref{lem:orbit} to
identify $(2m)^{-1}\sum_i\mu_i\int_{\Sigma_i}|Hx\cdot\nu_i|\,dS$ as the coefficient of $|t|$. The middle
disk contributes zero since $(Hx)\cdot\nu=0$, and the two outer caps contribute equally by reflection.
To compute the upper cap integral, let $k=d-1$ and write $z=\nu\cdot e_d\in[-1/2,1]$ and
$\nu_\perp=\sqrt{1-z^2}\,\theta$, with $\theta\in
S^{k-1}$. In these coordinates
\[
|(Hx)\cdot\nu|=(1-z^2)|\theta_1^2-\theta_2^2|,\qquad
 dS=(1-z^2)^{(k-2)/2}\,dz\,dS_\theta .
\]
For $\theta$ uniform on $S^{k-1}$, the polar angle $\phi$ of the first two coordinates is uniform
conditional on their radius. Using $\mathbb E(\theta_1^2+\theta_2^2)=2/k$ and the fact that the angular
average of $|\cos(2\phi)|$ is $2/\pi$, we obtain $\mathbb E|\theta_1^2-\theta_2^2|=4/(\pi k)$.
Substitution of $|S^{k-1}|=k\omega_k$ and $m=\omega_k\int_{-1/2}^1(1-z^2)^{k/2}\,dz$ into the cap
integral yields $4m/\pi$. Adding the reflected contribution and dividing by $2m$, we arrive at $4/\pi$.
\end{proof}

\section{High-dimensional bounds at equal volumes}\label{sec:high}

Suppose $m_1=m_2=m$. Reflection in the separating plane interchanges the reference
chambers, so relabeling preserves the distance in Theorem~\ref{thm:main}.
Write $\omega_d$ for the volume of the unit ball, $S_{d-1}=d\omega_d$ for the area
of its boundary, and $v_d$ for the fraction of the ball in $\{x_d\ge-1/2\}$.
The best equal-volume constant is
\[
 c_d^\star=\inf_{\alpha(E)>0}\frac{\delta(E)}{\alpha(E)^2},
\]
where $E$ ranges over finite-perimeter double bubbles with chamber volumes $(m,m)$.
By dilation invariance, $c_d^\star$ is independent of $m$.

\Needspace{4\baselineskip}
\begin{proposition}[Minimum deficit with no shared interface]\label{prop:separated}
Fix $d\ge2$ and a common chamber volume $m>0$. Let $g_d=v_d^{-1/d}-1$ and denote
the shared interface area by $J=\mathcal H^{d-1}(\partial^*E_1\cap\partial^*E_2)$.
With the normalization of Theorem~\ref{thm:main}, the minimum relative deficit among
clusters with $J=0$ is $g_d$, attained by two separated balls. Every competitor satisfies
$J/P(B)\ge g_d-\delta(E)$. The best constant satisfies
\[
c_d^\star\le g_d,\qquad
g_d\sim\sqrt{\frac{3}{2\pi}}\,d^{-3/2}(3/4)^{d/2}\quad(d\to\infty).
\]
\end{proposition}

\begin{proof}
We first compute the reference perimeter in units of the outer radius. Since dilation preserves
$J/P(B)$, $\alpha$ and $\delta$, we may take this radius to be one and center the outer spheres at $\pm
e_d/2$, so the common disk lies in $x_d=0$ and $m=\omega_d v_d$. Denote by $A_{\rm cap}$ the area of one
outer cap and by $D_0$ the area of the disk. In the upper chamber the field $x-e_d/2$ has outward normal
component $1$ on the cap and $1/2$ on the disk. By the divergence theorem, $dm=A_{\rm cap}+D_0/2$ and
hence $P(B)=2A_{\rm cap}+D_0=2dm$.

To relate the deficit to the shared interface, compare each chamber with a ball of the same volume, of
radius $r=v_d^{1/d}$ and perimeter $dm/r$. We apply the Euclidean isoperimetric inequality separately to
the two chambers \cite[(1.1)
and its equality case]{FMP}. Almost every interface point belongs to the reduced boundaries of exactly
two chambers, so $P(E_1)+P(E_2)=P(E)+J$. Summing the inequalities and dividing by $P(B)$, we obtain
$J/P(B)\ge 1/r-1-\delta(E)$, with deficit $g_d$ attained by two separated balls of radius $r$ for which
$J=0$.

To control the asymmetry of this pair, choose the centers more than $3+2r$ apart. The standard double
bubble has diameter $3$, so any rigid image can overlap at most one ball in positive volume. The total
labeled overlap is therefore at most $m$, and the sum of the chamberwise symmetric differences is at
least $4m-2m=2m$. It follows that $\alpha(E)\ge1$ and hence $c_d^\star\le g_d$.

The asymptotic deficit is determined by the missing spherical cap. Slicing the unit ball by latitude, we obtain
\[
1-v_d=\frac{\omega_{d-1}}{\omega_d}\int_{1/2}^1(1-z^2)^{(d-1)/2}\,dz .
\]
For $0<a<1$ and $n>-1$, write $I_n(a)=\int_a^1(1-z^2)^n\,dz$. Integration by parts yields
\begin{equation}\label{eq:cap}
 0\le \frac{(1-a^2)^{n+1}}{2a(n+1)}-I_n(a)
 =\frac{1}{2(n+1)}\int_a^1\frac{(1-z^2)^{n+1}}{z^2}\,dz
 \le \frac{1-a^2}{2(n+1)a^2}I_n(a).
\end{equation}
With $a=1/2$ and $n=(d-1)/2$ the relative error is $O(1/d)$, so $I_n(1/2)\sim \sqrt3\,(3/4)^{d/2}/d$.
Combining this estimate with the Stirling asymptotic $\omega_{d-1}/\omega_d\sim\sqrt{d/(2\pi)}$
determines the missing cap fraction. Since $1-v_d\to0$, we have $g_d=\exp(-(\log
v_d)/d)-1\sim(1-v_d)/d$, from which the stated asymptotic for $g_d$ follows.
\end{proof}

\Needspace{4\baselineskip}
\begin{proposition}[Convex perturbations fixing the separating disk]\label{prop:disk}
There is an absolute constant $C$ with the following property. Fix a sufficiently large
dimension $d$, a common chamber volume $m>0$, and the corresponding standard double bubble $B$.
There is a family of sheetwise smooth perturbations $E_s$ converging to $B$ as $s\to0$.
Each chamber is convex and has volume $m$. The clusters agree with $B$ on a neighborhood
of the closed separating disk, so the three sheets meet at $120^\circ$.
For all sufficiently small $s\ne0$, the asymmetry in Theorem~\ref{thm:main} is positive, and
\[
\limsup_{s\to0}\frac{\delta(E_s)}{\alpha(E_s)^2}\le C\sqrt d\,(3/4)^{d/2}.
\]
\end{proposition}

\begin{proof}
\emph{An exact volume coordinate.} To preserve volume while keeping the junction fixed, we prescribe the
radial volume change on the upper sphere and reflect the resulting chamber. We normalize the outer
radius to one, so $m=\omega_d v_d$, since dilation preserves $\alpha,\delta$, convexity and junction
angles. Center the upper sphere at $e_d/2$ and write $z=\omega\cdot
e_d$, with $d\sigma$ denoting surface measure and $S=S_{d-1}$. Choose a smooth cutoff
$0\le\chi=\chi_d(z)\le1$ which vanishes for $z\le-1/2+1/(2d)$, equals one for $z\ge-1/2+1/d$ and
satisfies $|\chi_d'|\le Cd$. With unmarked integrals taken over the unit sphere, define a mean-zero
speed $u$ and a radial function $\rho_s$ by
\[
 b=\frac{\int\chi z\,d\sigma}{\int\chi\,d\sigma},\qquad
 u(\omega)=\chi_d(z)(z-b),\qquad
 \rho_s(\omega)=(1+d s u(\omega))^{1/d}.
\]
We intersect the radial body about $e_d/2$ with $\{x_d\ge0\}$ and reflect it in $\{x_d=0\}$ to obtain
the second chamber. At fixed $d$ we choose $|s|$ small enough that $d|s|\,\|u\|_\infty<1/2$ and
$\|\rho_s-1\|_\infty<1/(4d)$. Every moving ray starts on the reference sphere at height at least
$1/(2d)$, so the layer swept along it stays above $1/(4d)$. Both chambers thus agree with the standard
ones throughout the strip $|x_d|<1/(4d)$ containing the junction. Integrating these signed layers, we
find that the upper chamber changes volume by exactly
\[
 \frac1d\int(\rho_s^d-1)\,d\sigma=s\int u\,d\sigma=0 .
\]
By reflection the lower chamber has the same volume.

To prove convexity, fix $d$ and use the convergence $\rho_s\to1$ in $C^2$. In coordinates centered at
the upper sphere center, define $G_s(y)=|y|^2/\rho_s(y/|y|)^2$ with $G_s(0)=0$. The Hessian converges
uniformly to $2I$ on the unit sphere and, by homogeneity, is positive definite off the origin for small
$s$. Along lines through the origin the one-sided derivatives there both vanish, so $G_s$ is convex on
every line. Its unit sublevel set and its intersection with the half-space are therefore convex, as is
the reflected chamber.

\emph{The second variation.} Since the deformation is supported above the separating plane, we can
compute the area change of the upper cap on the full radial sphere, whose area density is
$\rho_s^{d-1}(1+|\nabla_S\rho_s|^2/\rho_s^2)^{1/2}$, with $\nabla_S$ the spherical gradient. At $s=0$
the pointwise derivatives are $\dot\rho_0=u$ and $\ddot\rho_0=-(d-1)u^2$. Differentiating the integral,
we obtain $(d-1)\int u=0$ for the first area derivative and, for the second,
\[
 \int\!\left((d-1)(d-2)u^2+(d-1)\ddot\rho_0+|\nabla_Su|^2\right)d\sigma
   =\mathcal J(u),\qquad
 \mathcal J(f)=\int (|\nabla_S f|^2-(d-1)f^2)\,d\sigma .
\]
By reflection the second cap contributes the same amount, and the disk remains fixed throughout the
deformation. Hence $P''(0)=2\mathcal J(u)$ and $\lim_{s\to0}\delta(E_s)/s^2=\mathcal J(u)/P(B)$.

To estimate this quadratic form, subtract the coordinate function $z$, which satisfies $-\Delta_S
z=(d-1)z$. Integrating by parts in the polarized form, we find $\mathcal J(z,f)=0$ for every $f$, whence
\[
 \mathcal J(u)=\mathcal J(u-z)\le\int|\nabla_S(u-z)|^2\,d\sigma .
\]
Both terms of $\nabla_S(u-z)=(\chi-1)\nabla_Sz+(z-b)\nabla_S\chi$ vanish outside $T_d=\{z\le-1/2+1/d\}$.
Since $b$ is a weighted mean of $z$, we have $|b|\le1$, so the integrand is at most $Cd^2$ on $T_d$. To
estimate the area of this region, write $\tau_d=|T_d|_\sigma/S$ and $\kappa_d=|S^{d-2}|/S\asymp\sqrt d$.
Reflection and the latitude density imply $\tau_d=\kappa_d I_{(d-3)/2}(a)$ for $a=1/2-1/d$, and
\eqref{eq:cap} yields
\[
 \tau_d\le\frac{\kappa_d}{(d-1)a}(1-a^2)^{(d-1)/2}
         \le C d^{-1/2}(3/4)^{d/2}.
\]
Here the constant is absolute, since $a\ge1/4$ for $d\ge4$ and $(1-a^2)/(3/4)\le1+4/(3d)$. As $P(B)=2dm=2Sv_d$ and $v_d>1/2$, we conclude that
\[
 0\le\lim_{s\to0}\delta(E_s)/s^2\le Cd^2\tau_d .
\]

\emph{The asymmetry.} To compute the distance modulo rigid motions, observe that the construction
commutes with all transverse coordinate reflections, while axial reflection interchanges the two
chambers. The disk is stationary and the upper cap has normal speed $u$, whose absolute integral is the
same on the reflected cap. By Lemma~\ref{lem:orbit} and averaging over sign changes, we obtain
\[
 \lim_{s\to0}\frac{\alpha(E_s)}{|s|}
   =\frac1m\int_{\{z\ge-1/2\}}|u|\,d\sigma .
\]
For $d\ge4$ we have $\chi=1$ on $|z|\le1/4$. Pairing opposite latitudes and using the evenness of their
density, we can apply $|z-b|+|-z-b|\ge2|z|$ to bound the slope from below by $L_d/m$, where
$L_d=\int_{|z|\le1/4}|z|\,d\sigma$.

Integrating the latitude density, we obtain the explicit lower bound through the identity
\[
L_d=\frac{2|S^{d-2}|}{d-1}\big[1-(15/16)^{(d-1)/2}\big]
 \asymp\frac{S}{\sqrt d}.
\]
Since $m=Sv_d/d$, the slope is bounded below by $L_d/m\ge c\sqrt d$ for all sufficiently large $d$, with
$c>0$ absolute. At each such dimension, $\alpha(E_s)>0$ for all sufficiently small nonzero $s$. Dividing
the perimeter estimate by the square of the slope now bounds the limit superior by $C d\tau_d\le C\sqrt
d\,(3/4)^{d/2}$.
\end{proof}

Proposition~\ref{prop:separated} gives $c_d^\star\to0$ as $d\to\infty$ even at equal
volumes. The asymptotic order of $c_d^\star$ remains open. A second question concerns
the constant in Theorem~\ref{thm:main}: at fixed $d$, can it be chosen uniformly for
volume ratios $\tau$ tending to zero?

\end{document}